\documentclass[11pt,a4paper]{article}
\usepackage[T1]{fontenc}
\usepackage{xcolor}
\usepackage[normalem]{ulem}
\newif\ifshowrevisions
\showrevisionsfalse
\DeclareRobustCommand{\revadd}[1]{\ifshowrevisions{\color{red}#1}\else#1\fi}
\DeclareRobustCommand{\revdel}[1]{\ifshowrevisions{\color{red}\sout{#1}}\hspace{0.2em}\fi}
\usepackage{lmodern}
\usepackage[margin=27mm,headheight=14pt]{geometry}
\usepackage{amsmath,amssymb,amsthm,mathtools}
\usepackage{microtype}
\usepackage{fancyhdr}
\usepackage{graphicx}
\usepackage{float} % Keep the revised figure after the coordinate directions.
\usepackage[hidelinks]{hyperref}
\hypersetup{
  pdftitle={Uniform Singular Models for the Special Kahler Metric near a Quadratic Differential with a Quadruple Zero},
  pdfsubject={Uniform logarithmic comparison, transverse asymptotics, and tangential extension},
  pdfauthor={Shuo Wang and Bin Xu}
}
\newtheorem{maintheorem}{Theorem}

\newtheorem{lemma}{Lemma}[section]

\newtheorem{corollary}[lemma]{Corollary}
\theoremstyle{remark}

\theoremstyle{plain}
\newtheorem*{comparisonrestated}{Theorem~\ref{thm:uniform-logarithmic-comparison} (restated)}
\newtheorem*{behaviorrestated1}{Theorem~\ref{thm:normal-tangential-behavior}\textup{(1)} (restated)}
\newtheorem*{behaviorrestated2}{Theorem~\ref{thm:normal-tangential-behavior}\textup{(2)} (restated)}
\allowdisplaybreaks[1]
\title{Uniform Singular Models for the Special K\"ahler Metric near\\
a Quadratic Differential with a Quadruple Zero}
\author{Shuo Wang \and Bin Xu}
\date{}

\begin{document}

\maketitle

\begin{abstract}
In this paper, we study the special K\"ahler metric on the \revdel{regular locus of the }$\mathrm{SL}_2(\mathbb C)$ Hitchin base over a compact genus-two Riemann surface, restricting attention to a sufficiently small neighborhood \revadd{$\mathcal U$ }of a quadratic differential with a unique quadruple zero. \revdel{In this neighborhood, the discriminant locus consists of three strata, $\mathcal B_1$, $\mathcal B_{\mathrm{ab}}$, and $\mathcal B_4$, of zero types $(2,1,1)$, $(2,2)$, and $(4)$, respectively.}\revadd{The discriminant locus in $\mathcal U$ is the disjoint union of $\mathcal B_1\cap\mathcal U$, $\mathcal B_{\mathrm{ab}}\cap\mathcal U$, and $\mathcal B_4\cap\mathcal U$, whose zero types are $(2,1,1)$, $(2,2)$, and $(4)$, respectively.} The first two strata carry intrinsic special K\"ahler metrics, and their closures share the same two-dimensional complex tangent spaces along $\mathcal B_4\revadd{\cap\mathcal U}$. We prove that these intrinsic metrics extend smoothly to their respective closures and agree on these common tangent spaces. In contrast, as one approaches $\mathcal B_4$ through the regular locus, the special K\"ahler metric diverges in a complex direction transverse to both strata. We determine the coefficients of the logarithmic terms associated with the two strata. In addition, we establish a uniform two-sided comparison of the full metric with an explicit positive-definite $(1,1)$-form.
\end{abstract}


\section*{Introduction}
\phantomsection
\addcontentsline{toc}{section}{Introduction}

In 1987, Hitchin \cite{Hitchin1987Stable, Hitchin1987Self} studied the moduli spaces of stable Higgs bundles over compact Riemann surfaces and constructed an algebraically completely integrable system, now known as the Hitchin system. Freed \cite{Freed} later developed the theory of special K\"ahler manifolds and proved that the regular part of the base of an algebraically completely integrable system carries a natural special K\"ahler structure. Consequently, the regular locus of each Hitchin base carries such a structure. Baraglia--Huang \cite{BaragliaHuang} studied the Taylor expansion of the special K\"ahler metric at regular points using topological recursion, while Bruzzo--Dalakov \cite{BruzzoDalakov2024} gave an explicit description of the Gauss--Manin derivatives of Seiberg--Witten differentials on the regular Hitchin base.

We consider the $\mathrm{SL}_2(\mathbb C)$ Hitchin system. For a compact Riemann surface $C$ of genus $g\ge2$, its base is $\mathcal B\coloneqq H^0\left(C,K_C^2\right)$. Let $\mathcal B^{\mathrm{reg}}\subset\mathcal B$ denote the locus of quadratic differentials with only simple zeros, and set $\mathcal D\coloneqq\mathcal B\setminus\mathcal B^{\mathrm{reg}}$. Hitchin \cite{Hitchin2019} studied certain smooth strata of $\mathcal D$ corresponding to spectral curves with only nodal singularities and constructed integrable subsystems over them. Consequently, these strata carry intrinsic special K\"ahler structures. Hitchin \cite{Hitchin2021} subsequently extended this study to higher-rank Hitchin systems and derived an integral formula for the corresponding K\"ahler potential. By constructing adapted paths on normalized spectral curves and analyzing the associated period matrices, Huang--Wang--Xu \cite[Theorem~1.1.1]{HuangWangXu} further established logarithmic singularities of the special K\"ahler metric in transverse directions, while its tangential limit agrees with the intrinsic special K\"ahler metric on each stratum.

\begin{figure}[H]
\centering
\includegraphics[width=0.8\textwidth]{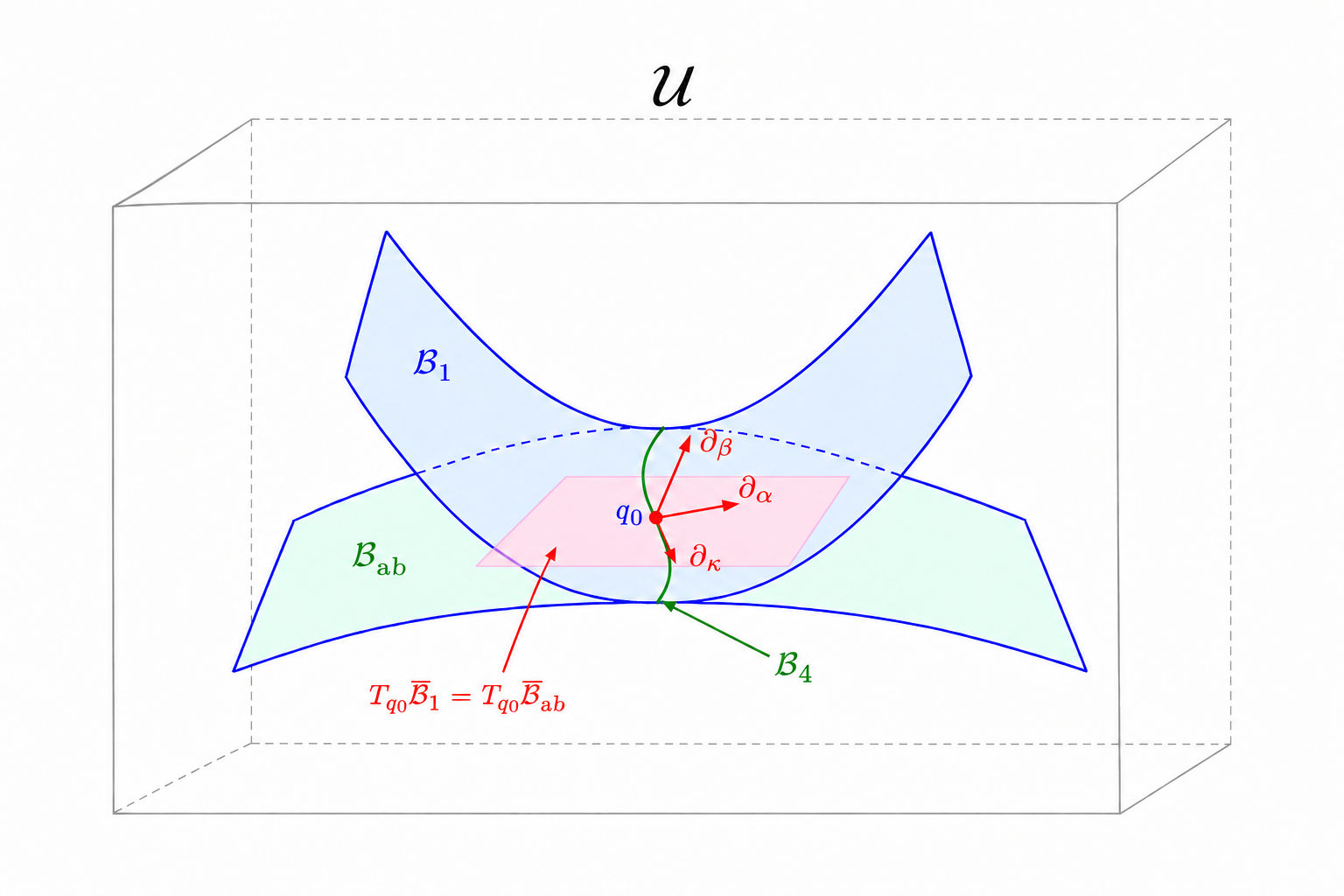}
\caption{\revdel{Schematic illustration of the discriminant locus near $q_0$. The closures of the two strata $\overline{\mathcal B}_1$ and $\overline{\mathcal B}_{\mathrm{ab}}$ meet along $\mathcal B_4$ and share the common tangent space $T_{q_0}\overline{\mathcal B}_1=T_{q_0}\overline{\mathcal B}_{\mathrm{ab}}=\operatorname{span}_{\mathbb C}\{u,v\}$. The arrow $n$ indicates a common transverse direction.}\revadd{Schematic illustration of the discriminant locus near $q_0$. The closures $\overline{\mathcal B}_1$ and $\overline{\mathcal B}_{\mathrm{ab}}$ meet along $\mathcal B_4$ and share the common tangent space $T_{q_0}\overline{\mathcal B}_1=T_{q_0}\overline{\mathcal B}_{\mathrm{ab}}=\operatorname{span}_{\mathbb C}\{\partial_\kappa,\partial_\alpha\}$. The arrow $\partial_\beta$ indicates a common transverse direction.}}
\label{fig:discriminant-geometry}
\end{figure}

In this paper, we assume that $C$ has genus two and fix a quadratic differential $q_0\in\mathcal B$ with a unique zero of order four. Let $\mathcal U\subset\mathcal B$ be a sufficiently small neighborhood of $q_0$. We study the special K\"ahler metric $\omega_{\mathrm{SK}}$ on $\mathcal U\cap\mathcal B^{\mathrm{reg}}$. \revdel{In this neighborhood, the discriminant locus $\mathcal D\cap\mathcal U$ consists of three smooth strata, $\mathcal B_1$, $\mathcal B_{\mathrm{ab}}$, and $\mathcal B_4$, corresponding to quadratic differentials of zero types $(2,1,1)$, $(2,2)$, and $(4)$, respectively.}\revadd{The discriminant locus $\mathcal D\cap\mathcal U$ is the disjoint union of the three smooth strata $\mathcal B_1\cap\mathcal U$, $\mathcal B_{\mathrm{ab}}\cap\mathcal U$, and $\mathcal B_4\cap\mathcal U$, corresponding to quadratic differentials of zero types $(2,1,1)$, $(2,2)$, and $(4)$, respectively.} Here $\mathcal B_{\mathrm{ab}}$ consists of global squares $q=\psi^2$, where $\psi\in H^0(C,K_C)$ has two simple zeros. The closures $\overline{\mathcal B}_1$ and $\overline{\mathcal B}_{\mathrm{ab}}$ are smooth complex surfaces of dimension two, tangent to each other along $\mathcal B_4$, as illustrated schematically in Figure~\ref{fig:discriminant-geometry}. The strata $\mathcal B_1$ and $\mathcal B_{\mathrm{ab}}$ carry intrinsic special K\"ahler metrics; see \cite[Section~6]{HuangWangXu}. We denote them by $\omega_{\mathrm{SK},\mathcal B_1}$ and $\omega_{\mathrm{SK},\mathcal B_{\mathrm{ab}}}$, respectively.

The spectral curve $\Sigma_{q_0}$ associated with $q_0$ has an $A_3$ singularity, making the construction and deformation of adapted paths used by Huang--Wang--Xu \cite{HuangWangXu} more involved. To obtain uniform estimates, we instead use an area-integral formula for the metric $\omega_{\mathrm{SK}}$, established on the regular Hitchin base by Mazzeo--Swoboda--Wei{\ss}--Witt \cite[Section~2.3, Eq.~(5)]{MazzeoSwobodaWeissWitt2019}, and extend it here to the intrinsic metrics $\omega_{\mathrm{SK},\mathcal B_1}$ and $\omega_{\mathrm{SK},\mathcal B_{\mathrm{ab}}}$ on $\mathcal B_1$ and $\mathcal B_{\mathrm{ab}}$, respectively. Our main result, Theorem~\ref{thm:uniform-logarithmic-comparison}, establishes a uniform two-sided comparison for the metric $\omega_{\mathrm{SK}}$ throughout $\mathcal U\cap\mathcal B^{\mathrm{reg}}$. Theorem~\ref{thm:normal-tangential-behavior} describes the singular behavior of $\omega_{\mathrm{SK}}$ in a common complex direction transverse to both $\mathcal B_1$ and $\mathcal B_{\mathrm{ab}}$, identifying the distinct logarithmic contributions from the two strata. It also proves that the intrinsic metrics $\omega_{\mathrm{SK},\mathcal B_1}$ and $\omega_{\mathrm{SK},\mathcal B_{\mathrm{ab}}}$ extend smoothly to their respective closures and agree as positive-definite forms on the common tangent spaces along $\mathcal B_4$. \revdel{Figure~\ref{fig:discriminant-geometry} schematically illustrates the common tangent space of the two strata at $q_0$, together with a common transverse direction.}

\ifshowrevisions
\par\noindent{\color{red}\small [Figure~\ref{fig:discriminant-geometry} has been moved below the description of the coordinate tangent directions. The image labels, the $\partial_\kappa$ arrow, and the caption have been revised.]}\par
\fi

Since $C$ has genus two, it is hyperelliptic, and hence we may represent it as the smooth compactification of $y^2=\prod_{k=1}^6(z-a_k)$, where $a_1,\ldots,a_6\in\mathbb C$ are distinct. After relabeling the branch points, set $a=a_1$, and use the same symbol to denote the point $(y,z)=(0,a)\in C$. After a suitable rescaling, we may assume that $q_0=(z-a)^2\xi^2$, where $\xi=\mathrm dz/y$.

Choose a local coordinate $s$ centered at $(0,a)\in C$ such that $z-a=s^2$, and fix a coordinate disk $U_a=\left\{|s|<r\right\}$, where $0<r<1$ and $\overline{U_a}$ is contained in the coordinate domain. Then
\[
\xi=h(s)\,\mathrm ds,\qquad h(s)=2\left(\prod_{k=2}^6\left(a+s^2-a_k\right)\right)^{-1/2}=h_0+h_2s^2+\cdots,\qquad h_0\ne0.
\]
Shrinking $U_a$ if necessary, $h$ is even, holomorphic, and nonvanishing near $\overline{U_a}$. Let $H$ be the holomorphic function determined by $h(s)=H(s^2)$. In particular, $H(0)=h_0$.

We introduce holomorphic coordinates $(\kappa,\alpha,\beta)$ on $\mathcal U$ by writing
\[
q=q(\kappa,\alpha,\beta)=\left(\kappa(z-a)^2+\alpha(z-a)+\beta\right)\xi^2,
\]
so that $q_0=q(1,0,0)$. After shrinking $\mathcal U$ if necessary, we assume $\kappa\ne0$ and set $t\coloneqq\beta-\alpha^2/(4\kappa)$. In these coordinates, the three strata satisfy
\[
\overline{\mathcal B}_1\cap\mathcal U=\{\beta=0\},\qquad\overline{\mathcal B}_{\mathrm{ab}}\cap\mathcal U=\{t=0\},\qquad\mathcal B_4\cap\mathcal U=\{\beta=t=0\}.
\]
For $q=q(\kappa,\alpha,\beta)\in\mathcal U\cap\mathcal B^{\mathrm{reg}}$, define
\[
\rho\coloneqq\max\left\{\left|\frac{\alpha}{\kappa}\right|^{1/2},\left|\frac{\beta}{\kappa}\right|^{1/4}\right\}>0,\qquad
\widehat\alpha\coloneqq\frac{\alpha}{\kappa\rho^2},\qquad
\widehat\beta\coloneqq\frac{\beta}{\kappa\rho^4},\qquad
\widehat\Delta\coloneqq\widehat\alpha^2-4\widehat\beta=-\frac{4t}{\kappa\rho^4}.
\]
Set
\[
\mathcal S\coloneqq\left\{(A,B)\in\mathbb C^2:\max(|A|,|B|)=1\right\},\qquad
\mathcal S^{\mathrm{reg}}\coloneqq\left\{(A,B)\in\mathcal S:B(A^2-4B)\ne0\right\}.
\]
Then $(\widehat\alpha,\widehat\beta)\in\mathcal S^{\mathrm{reg}}$. Define
\[
\Lambda_1\coloneqq\log\left(1+|\widehat\beta|^{-1}\right)=\log\left(1+\frac{|\kappa|\rho^4}{|\beta|}\right),\qquad\Lambda_2\coloneqq\log\left(1+|\widehat\Delta|^{-1}\right)=\log\left(1+\frac{|\kappa|\rho^4}{4|t|}\right).
\]
We introduce the following continuous positive-definite real $(1,1)$-form on $\mathcal U\cap\mathcal B^{\mathrm{reg}}$:
\[
\omega_{\log}\coloneqq\frac{\mathrm i}{2}\left(\mathrm d\kappa\wedge\mathrm d\bar\kappa+\mathrm d\alpha\wedge\mathrm d\bar\alpha+\frac{1+\Lambda_1}{\rho^2}\mathrm d\beta\wedge\mathrm d\bar\beta+\frac{\Lambda_2}{\rho^2}\mathrm dt\wedge\mathrm d\bar t\right).
\]
Throughout, inequalities between real $(1,1)$-forms are understood pointwise: $\omega_1\le\omega_2$ means that $-\mathrm i\left(\omega_2-\omega_1\right)\left(v,\overline v\right)\ge0$ for every $(1,0)$ tangent vector $v$.

\begin{maintheorem}\label{thm:uniform-logarithmic-comparison}
After shrinking $\mathcal U$ if necessary, there exist constants $c,C>0$ such that
\[
c\,\omega_{\log}\le\omega_{\mathrm{SK}}\le C\,\omega_{\log}\qquad\text{on }\mathcal U\cap\mathcal B^{\mathrm{reg}}.
\]
\end{maintheorem}

For each fixed $q'\in(\mathcal B_1\cup\mathcal B_{\mathrm{ab}})\cap\mathcal U$, Theorem~\ref{thm:uniform-logarithmic-comparison} yields a local comparison with logarithmic growth in the transverse direction: $\log(1+|\beta|^{-1})$ near $\mathcal B_1$ and $\log(1+|t|^{-1})$ near $\mathcal B_{\mathrm{ab}}$; see Corollary~\ref{cor:nodal-local-comparison}. These local comparisons are consistent with the logarithmic models of Huang--Wang--Xu \cite[Theorem~1.1.1]{HuangWangXu}. The theorem above provides a single model with comparison constants uniform throughout $\mathcal U\cap\mathcal B^{\mathrm{reg}}$, including as $q$ approaches $\mathcal B_4$.

The conormal directions to $\overline{\mathcal B}_1$ and $\overline{\mathcal B}_{\mathrm{ab}}$ are represented by $\mathrm d\beta$ and $\mathrm dt$, respectively. Since $\mathrm d\beta=\mathrm dt$ along $\mathcal B_4$, for every $q\in\mathcal B_4\cap\mathcal U$, we have
\begin{equation}\label{eq:common-tangent-plane}
T_q\overline{\mathcal B}_1=T_q\overline{\mathcal B}_{\mathrm{ab}}=\ker(\mathrm d\beta)_q=\operatorname{span}_{\mathbb C}\left\{\partial_\kappa,\partial_\alpha\right\}.
\end{equation}
Moreover, $\mathrm d\beta(\partial_\beta)=\mathrm dt(\partial_\beta)=1$, so $\partial_\beta$ is transverse to both strata.

\revadd{Figure~\ref{fig:discriminant-geometry} schematically illustrates the common tangent space of the two strata at $q_0$, together with a common transverse direction.}

\begin{maintheorem}\label{thm:normal-tangential-behavior}
After shrinking $\mathcal U$ if necessary, the following statements hold.
\begin{enumerate}
\item There exists a constant $C>0$ such that, for every $q\in\mathcal U\cap\mathcal B^{\mathrm{reg}}$,
\begin{equation}\label{eq:normal-logarithmic-asymptotics}
\left|\omega_{\mathrm{SK}}\left(\partial_\beta,\overline{\partial_\beta}\right)-\frac{\mathrm i\pi}{4|\kappa|\rho^2}\left(|h_0|^2\Lambda_1+\left|H\left(-\frac{\alpha}{2\kappa}\right)\right|^2\Lambda_2\right)\right|\le C\rho^{-2}.
\end{equation}
Moreover, $-\mathrm i\,\omega_{\mathrm{SK}}\left(\partial_\beta,\overline{\partial_\beta}\right)\to+\infty$ as $q\in\mathcal B^{\mathrm{reg}}$ approaches any point of $\mathcal B_4\cap\mathcal U$.

\item The metrics $\omega_{\mathrm{SK},\mathcal B_1}$ and $\omega_{\mathrm{SK},\mathcal B_{\mathrm{ab}}}$ extend smoothly as positive-definite \revadd{real $(1,1)$-}forms to $\overline{\mathcal B}_1\cap\mathcal U$ and $\overline{\mathcal B}_{\mathrm{ab}}\cap\mathcal U$, respectively\revdel{, and these extensions agree on the common tangent spaces \eqref{eq:common-tangent-plane}.}\revadd{. At every $q\in\mathcal B_4\cap\mathcal U$, these extensions agree on the common two-dimensional complex tangent space spanned by $\partial_\kappa$ and $\partial_\alpha$.} Denote this common form by $\omega_{\mathrm{SK},\mathcal B_4}$. Then, for $q=q(\kappa,0,0)\in\mathcal B_4\cap\mathcal U$ and $v=\dot\kappa\,\partial_\kappa+\dot\alpha\,\partial_\alpha$, we have
\[
\omega_{\mathrm{SK},\mathcal B_4}\left(v,\overline v\right)=\frac{\mathrm i}{4|\kappa|}\int_C\left|\left(\dot\kappa(z-a)+\dot\alpha\right)\xi\right|^2.
\]
\end{enumerate}
\end{maintheorem}

The logarithmic terms $\Lambda_1$ and $\Lambda_2$ diverge as $\widehat\beta\to0$ and $\widehat\Delta\to0$, respectively. The first term describes the logarithmic contribution of $\mathcal B_1$, where $q$ has one double zero and two simple zeros; the second describes that of $\mathcal B_{\mathrm{ab}}$, where $q$ has two double zeros. Even when both logarithms remain bounded, Theorem~\ref{thm:uniform-logarithmic-comparison} gives a lower bound of order $\rho^{-2}$ for $-\mathrm i\,\omega_{\mathrm{SK}}\left(\partial_\beta,\overline{\partial_\beta}\right)$, which therefore diverges as $q$ approaches $\mathcal B_4$ through the regular locus. In contrast, the intrinsic metrics on the two strata extend smoothly to their respective closures and agree as positive-definite forms on the common two-dimensional complex tangent spaces along $\mathcal B_4$.

This paper is organized as follows. Sections~\ref{sec:period-area} and~\ref{sec:integral-estimates} establish the area formula for the special K\"ahler metrics and the required integral estimates. Theorems~\ref{thm:uniform-logarithmic-comparison} and~\ref{thm:normal-tangential-behavior} are proved in Sections~\ref{sec:logarithmic-comparison} and~\ref{sec:normal-tangential-behavior}, respectively.

\section{Period coordinates and the area formula}\label{sec:period-area}

In this section, we use normalized spectral curves to construct period coordinates and establish a common area formula for the special K\"ahler metrics on $\mathcal B^{\mathrm{reg}}$, $\mathcal B_1$, and $\mathcal B_{\mathrm{ab}}$; see Lemma~\ref{lem:SK-area-formula}. Let $S$ be one of the strata $\mathcal B^{\mathrm{reg}}$, $\mathcal B_1$, $\mathcal B_{\mathrm{ab}}$, or $\mathcal B_4$.

\subsection{Normalized spectral curves and period coordinates}

Let $\pi\colon\operatorname{Tot}(K_C)\to C$ be the projection, and let $\vartheta$ denote both the tautological section of $\pi^*K_C$ and the associated holomorphic one-form on $\operatorname{Tot}(K_C)$. For $q\in\mathcal U$, define the spectral curve $\Sigma_q$ by the equation $\vartheta^2=\pi^*q$, and set $\pi_q\coloneqq\pi|_{\Sigma_q}$. Let $\nu_q\colon\widetilde\Sigma_q\to\Sigma_q$ be the normalization. Then $\widetilde\pi_q\coloneqq\pi_q\circ\nu_q\colon\widetilde\Sigma_q\to C$ is a possibly branched double cover, whose covering involution is denoted by $\widetilde\iota_q$. Let $\widetilde\vartheta_q\in H^0\left(\widetilde\Sigma_q,K_{\widetilde\Sigma_q}\right)$ be the pullback of $\vartheta$ under the natural map $\widetilde\Sigma_q\to\operatorname{Tot}(K_C)$. We use the superscript $-$ to denote the corresponding anti-invariant subspaces.

For $q\in S\cap\mathcal U$, the normalization $\widetilde\Sigma_q$ is a smooth curve of genus five when $S=\mathcal B^{\mathrm{reg}}$, a connected curve of genus four when $S=\mathcal B_1$, and the disjoint union $C\sqcup C$ when $S=\mathcal B_{\mathrm{ab}}$ or $\mathcal B_4$. In the first case, we identify $\widetilde\Sigma_q$ with $\Sigma_q$ and set $\vartheta_q\coloneqq\vartheta|_{\Sigma_q}$; in the last two cases, $\widetilde\iota_q$ exchanges the two components. Consequently,
\[
\dim_{\mathbb C}H^0\left(\widetilde\Sigma_q,K_{\widetilde\Sigma_q}\right)^-=
\begin{cases}
3,&S=\mathcal B^{\mathrm{reg}},\\
2,&S=\mathcal B_1,\mathcal B_{\mathrm{ab}},\text{ or }\mathcal B_4.
\end{cases}
\]
The corresponding real anti-invariant homology spaces have dimensions six and four, respectively. Thus their symplectic bases consist of three and two pairs of paths, respectively. We identify $T_q\mathcal B$ with $H^0\left(C,K_C^2\right)$ through the correspondence
\[
v=\dot\kappa\,\partial_\kappa+\dot\alpha\,\partial_\alpha+\dot\beta\,\partial_\beta\longmapsto\dot q(v)\coloneqq\left(\dot\kappa(z-a)^2+\dot\alpha(z-a)+\dot\beta\right)\xi^2.
\]

The following identification will be used to differentiate the periods and derive the area formula in Lemma~\ref{lem:SK-area-formula}.

\begin{lemma}\label{lem:normalized-tangent-differentials}
Suppose $S\ne\mathcal B_4$. For every $q\in S\cap\mathcal U$, the correspondence
\[
T_qS\longrightarrow H^0\left(\widetilde\Sigma_q,K_{\widetilde\Sigma_q}\right)^-,\qquad\dot q\longmapsto\widetilde\Theta_{\dot q}=\frac{\widetilde\pi_q^*\dot q}{2\widetilde\vartheta_q},
\]
is a complex-linear isomorphism.
\end{lemma}

\begin{proof}
Set $D_q\coloneqq\left\lfloor\operatorname{div}(q)/2\right\rfloor$ and $\widetilde D_q\coloneqq\widetilde\pi_q^*D_q$. By \cite[Corollary~2.1.3]{HuangWangXu}, the correspondence $\dot q\mapsto\widetilde\Theta_{\dot q}$ induces an isomorphism
\[
H^0\left(C,K_C^2\right)\simeq H^0\left(\widetilde\Sigma_q,K_{\widetilde\Sigma_q}\left(\widetilde D_q\right)\right)^-.
\]
By \cite[Lemma~2.1.1]{HuangWangXu}, $\widetilde\Theta_{\dot q}$ is holomorphic precisely when $\dot q\in H^0\left(C,K_C^2(-D_q)\right)$.

For $S=\mathcal B_1$ or $\mathcal B_{\mathrm{ab}}$, the tangent-space descriptions in \cite[Corollary~3.3.3 and Theorem~5.2.2]{HuangWangXu} give $T_qS=H^0\left(C,K_C^2(-D_q)\right)$. The same equality holds for $S=\mathcal B^{\mathrm{reg}}$, since $D_q=0$. Restricting the preceding isomorphism proves the assertion.
\end{proof}

We now construct symplectic paths on the normalized spectral curves and use their periods to describe the metrics. Let $a_j,b_j$, $j=1,2$, be loops in $C\setminus\overline{U_a}$ representing a symplectic basis of $H_1\left(C,\mathbb Z\right)$. After shrinking $\mathcal U$ if necessary, for every $q\in\mathcal U$, all four zeros of $q$, counted with multiplicity, lie in $U_a$, and the covering $\widetilde\pi_q$ splits over $C\setminus U_a$ into two disjoint sheets which we label consistently by $+$ and $-$. Denote the lifts of $a_j,b_j$ to these sheets by $a_{j,q}^{\pm}$ and $b_{j,q}^{\pm}$, respectively. Set
\[
A_{j,q}\coloneqq\frac{a_{j,q}^+-a_{j,q}^-}{\sqrt2},\qquad B_{j,q}\coloneqq\frac{b_{j,q}^+-b_{j,q}^-}{\sqrt2},\qquad j=1,2.
\]
Here and below, paths are understood up to homology and may have real coefficients. The paths $\left\{A_{j,q},B_{j,q}\right\}_{j=1}^2$ are anti-invariant, can be chosen consistently throughout $\mathcal U$, and satisfy
\[
\left\langle A_{i,q},B_{j,q}\right\rangle=\delta_{ij},\qquad\left\langle A_{i,q},A_{j,q}\right\rangle=\left\langle B_{i,q},B_{j,q}\right\rangle=0.
\]
For $q\in\left(\mathcal B_1\cup\mathcal B_{\mathrm{ab}}\cup\mathcal B_4\right)\cap\mathcal U$, the four paths form a symplectic basis of $H_1\left(\widetilde\Sigma_q,\mathbb R\right)^-$ by the preceding dimension count.

For $q\in\mathcal U\cap\mathcal B^{\mathrm{reg}}$, the surface $\pi_q^{-1}\left(\overline{U_a}\right)$ is connected of genus one with two boundary components. Choose two embedded arcs joining three distinct branch points in $U_a$, which meet only at their common endpoint, have distinct tangent lines there, and contain no other branch points. Their inverse images under $\pi_q$, with suitable orientations, define anti-invariant paths $A_{3,q},B_{3,q}$ satisfying $\left\langle A_{3,q},B_{3,q}\right\rangle=1$. These paths have zero intersection with the four external paths. Consequently, $\left\{A_{j,q},B_{j,q}\right\}_{j=1}^3$ forms a symplectic basis of $H_1\left(\Sigma_q,\mathbb R\right)^-$.

Since the external paths $A_{j,q},B_{j,q}$, $j=1,2$, are defined for every $q\in\mathcal U$, we define the following functions on $\mathcal U$:
\[
\mathfrak z_j(q)\coloneqq\int_{A_{j,q}}\widetilde\vartheta_q,\qquad\mathfrak w_j(q)\coloneqq\int_{B_{j,q}}\widetilde\vartheta_q,\qquad j=1,2.
\]
Fix $q'\in\mathcal U\cap\mathcal B^{\mathrm{reg}}$ and a sufficiently small simply connected neighborhood $\mathcal V\subset\mathcal U\cap\mathcal B^{\mathrm{reg}}$ of $q'$. For every $q\in\mathcal V$, choose the third pair $A_{3,q},B_{3,q}$ by Gauss--Manin flat transport from $q'$. We define the following functions on $\mathcal V$:
\[
\mathfrak z_3(q)\coloneqq\int_{A_{3,q}}\vartheta_q,\qquad\mathfrak w_3(q)\coloneqq\int_{B_{3,q}}\vartheta_q.
\]
By the period description for special K\"ahler structures in \cite{BaragliaHuang,HuangWangXu}, the pairs $\left\{\mathfrak z_j,\mathfrak w_j\right\}_{j=1}^2$ restrict to local conjugate special coordinates on $\mathcal B_1\cap\mathcal U$ and $\mathcal B_{\mathrm{ab}}\cap\mathcal U$, while $\left\{\mathfrak z_j,\mathfrak w_j\right\}_{j=1}^3$ form local conjugate special coordinates on $\mathcal V$. For the special coordinates defined above, differentiation along a tangent vector $\dot q\in T_qS$ gives
\[
\mathrm d\mathfrak z_j(\dot q)=\int_{A_{j,q}}\widetilde\Theta_{\dot q},\qquad\mathrm d\mathfrak w_j(\dot q)=\int_{B_{j,q}}\widetilde\Theta_{\dot q}.
\]

\subsection{The special K\"ahler area formula}

We now express the metrics in terms of the period coordinates constructed above. For $S\ne\mathcal B_4$, let $\omega_{\mathrm{SK},S}$ denote the corresponding metric, namely $\omega_{\mathrm{SK},\mathcal B_1}$ and $\omega_{\mathrm{SK},\mathcal B_{\mathrm{ab}}}$ on $\mathcal B_1$ and $\mathcal B_{\mathrm{ab}}$, respectively, with $\omega_{\mathrm{SK},\mathcal B^{\mathrm{reg}}}=\omega_{\mathrm{SK}}$. By the period description of the special K\"ahler structures \cite{BaragliaHuang,HuangWangXu}, we have
\begin{equation}\label{eq:SK-period-form}
\omega_{\mathrm{SK},S}=\frac14\sum_j\left(\mathrm d\mathfrak w_j\wedge\mathrm d\overline{\mathfrak z_j}-\mathrm d\mathfrak z_j\wedge\mathrm d\overline{\mathfrak w_j}\right),
\end{equation}
where the sum runs over the corresponding period pairs.

Let $Q_1,Q_2\in H^0\left(C,K_C^2\right)$, with $Q_2\ne0$. In a local holomorphic coordinate $s$, write $Q_i=f_i(s)\,\mathrm ds^2$ for $i=1,2$. We define the area density
\begin{equation}\label{eq:area-density}
\frac{|Q_1|^2}{|Q_2|}\coloneqq\frac{|f_1(s)|^2}{|f_2(s)|}\,\mathrm dA_s,\qquad\mathrm dA_s\coloneqq\frac{\mathrm i}{2}\,\mathrm ds\wedge\mathrm d\bar s.
\end{equation}
This definition is coordinate-independent and gives a globally defined area density on $C$, possibly singular at the zeros of $Q_2$. Similarly, for a holomorphic one-form $\eta=f(s)\,\mathrm ds$, we define the area density
\[
|\eta|^2\coloneqq\frac{\mathrm i}{2}\eta\wedge\overline\eta=|f(s)|^2\,\mathrm dA_s.
\]

The following formula plays a central role in this section and allows us to use integrals on $C$ both for the estimates on the regular locus and for the tangential extensions on the two nodal strata.

\begin{lemma}\label{lem:SK-area-formula}
Suppose $S\ne\mathcal B_4$. For every $q\in S\cap\mathcal U$ and $\dot q\in T_qS$, we have
\[
\omega_{\mathrm{SK},S}\left(\dot q,\overline{\dot q}\right)=\frac{\mathrm i}{4}\int_C\frac{|\dot q|^2}{|q|}.
\]
\end{lemma}

\begin{proof}
Fix $q\in S\cap\mathcal U$ and $\dot q\in T_qS$. By Lemma~\ref{lem:normalized-tangent-differentials}, $\widetilde\Theta_{\dot q}=\widetilde\pi_q^*\dot q/\left(2\widetilde\vartheta_q\right)$ is an anti-invariant holomorphic one-form on $\widetilde\Sigma_q$.

By \eqref{eq:SK-period-form}, the period differentiation formulas, and the Riemann bilinear relations, we obtain
\[
\begin{aligned}
\omega_{\mathrm{SK},S}\left(\dot q,\overline{\dot q}\right)&=\frac14\sum_j\left(\mathrm d\mathfrak w_j(\dot q)\,\overline{\mathrm d\mathfrak z_j(\dot q)}-\mathrm d\mathfrak z_j(\dot q)\,\overline{\mathrm d\mathfrak w_j(\dot q)}\right)\\
&=\frac14\sum_j\left(\int_{B_{j,q}}\widetilde\Theta_{\dot q}\,\overline{\int_{A_{j,q}}\widetilde\Theta_{\dot q}}-\int_{A_{j,q}}\widetilde\Theta_{\dot q}\,\overline{\int_{B_{j,q}}\widetilde\Theta_{\dot q}}\right)=-\frac14\int_{\widetilde\Sigma_q}\widetilde\Theta_{\dot q}\wedge\overline{\widetilde\Theta_{\dot q}}.
\end{aligned}
\]
Let $(U,s)$ be a coordinate chart on $C$, and write $q=Q(s)\,\mathrm ds^2$ and $\dot q=T(s)\,\mathrm ds^2$. Away from the zeros of $q$, the covering $\widetilde\pi_q$ is locally unbranched, and on each of its two sheets,
\[
\widetilde\Theta_{\dot q}\wedge\overline{\widetilde\Theta_{\dot q}}=\frac14\widetilde\pi_q^*\left(\frac{|T(s)|^2}{|Q(s)|}\,\mathrm ds\wedge\mathrm d\bar s\right).
\]
The density $|\dot q|^2/|q|$ is locally integrable at the zeros of $q$. Indeed, near a simple zero $s_0$, we have $|T(s)|^2/|Q(s)|=O\left(|s-s_0|^{-1}\right)$, which is locally integrable. At a double zero, choose $s$ centered at the zero and write $q=s^2b(s)\,\mathrm ds^2$, where $b(0)\ne0$. Since $\dot q\in T_qS$, the tangent-space description in Lemma~\ref{lem:normalized-tangent-differentials} gives $\dot q=sT_1(s)\,\mathrm ds^2$ for some holomorphic function $T_1$. Thus $|T(s)|^2/|Q(s)|=|T_1(s)|^2/|b(s)|$, which is bounded near the zero.

Consequently, integrating over the two sheets and using \eqref{eq:area-density}, we obtain
\[
-\frac14\int_{\widetilde\pi_q^{-1}(U)}\widetilde\Theta_{\dot q}\wedge\overline{\widetilde\Theta_{\dot q}}=-\frac18\int_U\frac{|T(s)|^2}{|Q(s)|}\,\mathrm ds\wedge\mathrm d\bar s=\frac{\mathrm i}{4}\int_U\frac{|\dot q|^2}{|q|}.
\]
A partition of unity on $C$ gives the asserted identity.
\end{proof}

The area formula reduces the study of the metric to integrals on $C$. Since all zeros of $q$ lie in $U_a$, the singular behavior is governed by the local quartic polynomial $\kappa s^4+\alpha s^2+\beta$. In the next section, we establish the uniform integral estimates needed for the two main theorems, together with a smooth-dependence result for the tangential extensions.

\section{Integral estimates}\label{sec:integral-estimates}

In this section, we establish the integral estimates needed for the two main theorems. We retain the notation of the Introduction and write
\[
P(u)\coloneqq u^4+Au^2+B,\qquad D\coloneqq A^2-4B,\quad\text{for} (A,B)\in\mathcal S.
\]
Here $\mathrm dA_u\coloneqq\frac{\mathrm i}{2}\,\mathrm du\wedge\mathrm d\bar u$ denotes the Euclidean area element on $\mathbb C$. We first establish uniform estimates for integrals involving $|P(u)|^{-1}$, including the logarithmic contributions as $B\to0$ or $D\to0$. These estimates yield the uniform comparison in Theorem~\ref{thm:uniform-logarithmic-comparison} and the transverse expansion in Theorem~\ref{thm:normal-tangential-behavior}. Finally, we establish the smooth parameter dependence of integrals with moving singularities, which is used to prove the tangential extension.

\subsection{Elementary integral estimates}

The first lemma controls $P$ away from its roots and will be used to estimate the outer annuli in the proofs of Theorems~\ref{thm:uniform-logarithmic-comparison} and~\ref{thm:normal-tangential-behavior}\textup{(1)}.

\begin{lemma}\label{lem:quartic-bounds}
For $|u|\ge2$ and $R\ge2$, we have
\[
\frac{11}{16}|u|^4\le|P(u)|\le\frac{21}{16}|u|^4,\qquad\int_{|u|>R}\frac{\mathrm dA_u}{|P(u)|}\le\frac{16\pi}{11R^2}.
\]
In particular, all roots of $P$ lie in $|u|<2$.
\end{lemma}

\begin{proof}
For $|u|\ge2$, the bounds $|A|,|B|\le1$ give
\[
\left|\frac A{u^2}+\frac B{u^4}\right|\le|u|^{-2}+|u|^{-4}\le\frac5{16}.
\]
Writing $P(u)=u^4(1+A/u^2+B/u^4)$ proves the two-sided bound.
In particular, $P$ has no zeros in $|u|\ge2$. The lower bound gives
\[
\int_{|u|>R}\frac{\mathrm dA_u}{|P(u)|}\le\frac{16}{11}\int_{|u|>R}|u|^{-4}\,\mathrm dA_u=\frac{32\pi}{11}\int_R^\infty r^{-3}\,\mathrm dr=\frac{16\pi}{11}R^{-2}.
\]
\end{proof}

The next estimate will control the integrals near simple roots in the proof of Lemma~\ref{lem:even-weighted-quartic}.

\begin{lemma}\label{lem:elementary-bounds}
For every $b\in\mathbb C$ with $|b|<2$, we have
\[
\int_{|u|<2}\frac{\mathrm dA_u}{|u-b|}
\le8\pi.
\]
\end{lemma}

\begin{proof}
Setting $v=u-b$, we obtain
\[
\int_{|u|<2}\frac{\mathrm dA_u}{|u-b|}\le\int_{|v|<4}\frac{\mathrm dA_v}{|v|}=8\pi.
\]
\end{proof}

For a pair of coalescing roots, we need the following logarithmic estimate. It will be applied after changes of variable in Lemma~\ref{lem:even-weighted-quartic}.

\begin{lemma}\label{lem:quadratic-node}
Fix $d>0$. There exists $C>0$, depending only on $d$, such that
\[
\left|\int_{|u|<d}\frac{\mathrm dA_u}{\left|u^2-\lambda\right|}-\pi\log\frac1{|\lambda|}\right|\le C,\quad\text{and}\quad\int_{|u|<d}\frac{|u|\,\mathrm dA_u}{\left|u^2-\lambda\right|}\le C,\qquad \text{for }\ 0<|\lambda|<\frac{d^2}{16}.
\]
Moreover, for every $\phi\in C^1\left(\left\{|u|\le d\right\}\right)$,
\[
\left|\int_{|u|<d}\frac{\phi(u)}{\left|u^2-\lambda\right|}\,\mathrm dA_u-\pi\phi(0)\log\frac1{|\lambda|}\right|\le C\|\phi\|_{C^1}.
\]
\end{lemma}

\begin{proof}
Split the disk $|u|<d$ into the inner disk $|u|<2\sqrt{|\lambda|}$ and the outer annulus $2\sqrt{|\lambda|}\le|u|<d$. On the inner disk, the substitution $u=\sqrt{\lambda}\,v$ gives
\begin{align}
\int_{|u|<2\sqrt{|\lambda|}}\frac{\mathrm dA_u}{\left|u^2-\lambda\right|}&=\int_{|v|<2}\frac{\mathrm dA_v}{\left|v^2-1\right|}\le C,\label{eq:inner-unweighted}\\
\int_{|u|<2\sqrt{|\lambda|}}\frac{|u|\,\mathrm dA_u}{\left|u^2-\lambda\right|}&=\sqrt{|\lambda|}\int_{|v|<2}\frac{|v|\,\mathrm dA_v}{\left|v^2-1\right|}\le C\sqrt{|\lambda|}.\label{eq:inner-weighted}
\end{align}
Both integrals are finite since the singularities at $v=\pm1$ are locally integrable. On the outer annulus, $|\lambda/u^2|\le1/4$, and hence
\[
\left|\frac1{|u^2-\lambda|}-\frac1{|u|^2}\right|\le\frac{4|\lambda|}{3|u|^4},\qquad\frac{|u|}{|u^2-\lambda|}\le\frac4{3|u|}.
\]
Integrating these inequalities gives
\begin{align}
&\int_{2\sqrt{|\lambda|}\le|u|<d}\left|\frac1{|u^2-\lambda|}-\frac1{|u|^2}\right|\,\mathrm dA_u\le\int_{2\sqrt{|\lambda|}\le|u|<d}\frac{4|\lambda|}{3|u|^4}\,\mathrm dA_u=\frac{8\pi|\lambda|}{3}\int_{2\sqrt{|\lambda|}}^d r^{-3}\,\mathrm dr\le\frac{\pi}{3}.\label{eq:outer-error-unweighted}\\[2mm]
&\int_{2\sqrt{|\lambda|}\le|u|<d}\frac{|u|\,\mathrm dA_u}{|u^2-\lambda|}\le\frac43\int_{2\sqrt{|\lambda|}\le|u|<d}\frac{\mathrm dA_u}{|u|}=\frac{8\pi}{3}\int_{2\sqrt{|\lambda|}}^d\mathrm dr\le\frac{8\pi d}{3}.\label{eq:outer-weighted}
\end{align}
Moreover,
\begin{equation}\label{eq:outer-logarithmic}
\int_{2\sqrt{|\lambda|}\le|u|<d}\frac{\mathrm dA_u}{|u|^2}=2\pi\int_{2\sqrt{|\lambda|}}^d\frac{\mathrm dr}{r}=\pi\log\frac1{|\lambda|}+2\pi\log\frac d2.
\end{equation}
Together, \eqref{eq:inner-unweighted}, \eqref{eq:outer-error-unweighted}, and \eqref{eq:outer-logarithmic} prove the first assertion, while \eqref{eq:inner-weighted} and \eqref{eq:outer-weighted} prove the second.

Finally, write
\[
\int_{|u|<d}\frac{\phi(u)}{\left|u^2-\lambda\right|}\,\mathrm dA_u={}\phi(0)\int_{|u|<d}\frac{\mathrm dA_u}{\left|u^2-\lambda\right|}+\int_{|u|<d}\frac{\phi(u)-\phi(0)}{\left|u^2-\lambda\right|}\,\mathrm dA_u.
\]
Since $|\phi(u)-\phi(0)|\le\|\phi\|_{C^1}|u|$, the preceding estimates give the assertion.
\end{proof}

\subsection{Uniform weighted quartic estimates}

We now combine these estimates to separate the logarithmic terms associated with $B=0$ and $D=0$. The following lemma will be applied to squared moduli of polynomials in Theorem~\ref{thm:uniform-logarithmic-comparison} and to $|h(\rho u)|^2$ in Theorem~\ref{thm:normal-tangential-behavior}\textup{(1)}.

\begin{lemma}\label{lem:even-weighted-quartic}
There exists an absolute constant $C>0$ such that, for every $(A,B)\in\mathcal S^{\mathrm{reg}}$ and every even $f\in C^1\left(\left\{|u|\le2\right\};\mathbb C\right)$, we have
\begin{equation}\label{eq:even-weighted-quartic}
\int_{|u|<2}\frac{f(u)}{|P(u)|}\,\mathrm dA_u=\pi f(0)\log\left(1+\frac{1}{|B|}\right)+\pi f\left(\sqrt{-A/2}\right)\log\left(1+\frac{1}{|D|}\right)+E,
\end{equation}
where $|E|\le C\|f\|_{C^1}$.
\end{lemma}

Note that $f\left(\sqrt{-A/2}\right)$ is independent of the choice of square root, since $f$ is even.

\begin{proof}[Proof of Lemma~\ref{lem:even-weighted-quartic}]
Fix $0<\delta<1/8$. The regions $|B|<\delta$ and $|D|<\delta$ in $\mathcal S$ are disjoint, and each implies $|A|=1$. Their complement is a compact subset of $\mathcal S^{\mathrm{reg}}$. We treat the three regions separately, decreasing $\delta$ as necessary.

\medskip
\noindent\textbf{Region 1: $|B|<\delta$ and $|A|=1$.}

In this case, the polynomial $P(u)=u^4+Au^2+B$ has four distinct roots $u_1,u_2,u_3,u_4$. After suitable labeling, $u_1,u_2$ tend to $0$, while $u_3,u_4$ tend to $\pm\sqrt{-A}$, respectively, as $B\to0$, uniformly for $|A|=1$.

Let $G(v)\coloneqq v\sqrt{1+v^2}$, where the square root is chosen to take the value $1$ at $v=0$. Since $G'(0)=1$, it has a holomorphic local inverse $g=G^{-1}$ near $0$. Choose constants $d,M,r_0>0$ such that $g$ is holomorphic near $|w|\le d$ and satisfies
\[
\sup_{|w|\le d}\left(|g'(w)|+|g''(w)|\right)\le M,\quad\text{and}\quad\left\{|v|<r_0\right\}\subset\left\{g(w):|w|<d\right\}\subset\left\{|v|<2\right\}.
\]
For each fixed $A$ with $|A|=1$, choose $\zeta\in\mathbb C$ with $\zeta^2=A$ and make the local change of variable
\[
w\coloneqq A\cdot G\left(\zeta^{-1}u\right)=u\sqrt{A+u^2}
\]
near $u=0$. Then $P(u)=w^2+B$, and the corresponding local inverse is $u=\psi_A(w)\coloneqq\zeta\,g(w/A)$. Since $|A|=1$, for $|w|<d$, we have
\[
|\psi_A'(w)|+|\psi_A''(w)|\le M,\qquad\left\{|u|<r_0\right\}\subset\left\{\psi_A(w)\colon|w|<d\right\}\subset\left\{|u|<2\right\}.
\]
Decrease $\delta$ so that $\sqrt\delta<\min\left\{d,r_0/(2M)\right\}$ and $\delta<d^2/16$. The solutions $w=\pm\sqrt{-B}$ correspond to the two roots near zero, $u_1=\psi_A\left(\sqrt{-B}\right)$ and $u_2=\psi_A\left(-\sqrt{-B}\right)$, which satisfy $|u_1|,|u_2|<r_0/2$.

Set $\phi(w)\coloneqq f(\psi_A(w))\left|\psi_A'(w)\right|^2$. The uniform derivative bounds and the chain rule give $\|\phi\|_{C^1}\le C\|f\|_{C^1}$. Since $\psi_A(0)=0$ and $\left|\psi_A'(0)\right|=1$, we have $\phi(0)=f(0)$. Applying Lemma~\ref{lem:quadratic-node} with $\lambda=-B$, we obtain
\[
\left|\int_{\left\{\psi_A(w):|w|<d\right\}}\frac{f(u)\,\mathrm dA_u}{|P(u)|}-\pi f(0)\log\frac1{|B|}\right|=\left|\int_{|w|<d}\frac{\phi(w)\,\mathrm dA_w}{\left|w^2+B\right|}-\pi f(0)\log\frac1{|B|}\right|\le C\|f\|_{C^1}.
\]
On the complement $\left\{|u|<2\right\}\setminus\left\{\psi_A(w):|w|<d\right\}$, we have $|u|\ge r_0$, and hence $|u-u_1|,|u-u_2|\ge r_0/2$. Moreover, after decreasing $\delta$ if necessary, the remaining roots satisfy $|u_3-u_4|\ge c>0$ uniformly in $A$ and $B$. Using $P(u)=\prod_{j=1}^4(u-u_j)$, we obtain
\[
\frac1{|P(u)|}\le\frac4{r_0^2|u-u_3||u-u_4|}\le C\left(\frac1{|u-u_3|}+\frac1{|u-u_4|}\right).
\]
Since all roots of $P(u)$ lie in $|u|<2$ by Lemma~\ref{lem:quartic-bounds}, Lemma~\ref{lem:elementary-bounds} gives
\[
\left|\int_{\left\{|u|<2\right\}\setminus\left\{\psi_A(w):|w|<d\right\}}\frac{f(u)}{|P(u)|}\,\mathrm dA_u\right|\le C\int_{|u|<2}\frac{|f(u)|\mathrm dA_u}{|u-u_3|}+C\int_{|u|<2}\frac{|f(u)|\mathrm dA_u}{|u-u_4|}\le C\|f\|_{C^0}.
\]
Combining the estimates on $\left\{\psi_A(w):|w|<d\right\}$ and $\left\{|u|<2\right\}\setminus\left\{\psi_A(w)\colon|w|<d\right\}$, we obtain
\[
\left|\int_{|u|<2}\frac{f(u)}{|P(u)|}\,\mathrm dA_u-\pi f(0)\log\frac1{|B|}\right|\le C\|f\|_{C^1}.
\]
Finally, since $|B|<\delta$ and $|D|\ge1-4\delta>1/2$, we have
\[
\left|\log\left(1+\frac{1}{|B|}\right)-\log\frac1{|B|}\right|\le\log(1+\delta),\qquad\log\left(1+\frac{1}{|D|}\right)\le\log3.
\]
Together with the preceding integral estimate, these bounds prove \eqref{eq:even-weighted-quartic} in this region.

\medskip
\noindent\textbf{Region 2: $|D|<\delta$ and $|A|=1$.}

In this case, the four roots of $P(u)$ form two pairs approaching $\pm\sqrt{-A/2}$, respectively, as $D\to0$. Set $w=u^2+A/2$, so that $P(u)=w^2-D/4$.

Fix $0<d<1/4$. Since $|w-A/2|\ge1/2-d>0$ for $|w|\le d$, the map $w=u^2+A/2$ has two holomorphic inverse branches on this disk, given by $u_\pm(w,A)\coloneqq\pm\sqrt{w-A/2}$. Since $1/4<|u_\pm|^2<3/4$, the identities $\partial_wu_\pm=\left(2u_\pm\right)^{-1}$ and $\partial_w^2u_\pm=-\left(4u_\pm^3\right)^{-1}$ give uniform bounds for the first two derivatives. The preimage of $|w|<d$ under $w=u^2+A/2$ is
\[
\left\{u:\left|u^2+\frac A2\right|<d\right\}=U_+\sqcup U_-,\qquad U_\pm\coloneqq\left\{u_\pm(w,A):|w|<d\right\}\subset\left\{|u|<2\right\}.
\]
Set $\phi_\pm(w)\coloneqq f(u_\pm(w,A))\left|\partial_wu_\pm(w,A)\right|^2$. The uniform derivative bounds and the chain rule give $\|\phi_\pm\|_{C^1}\le C\|f\|_{C^1}$. Since $f$ is even and $\left|\partial_wu_\pm(0,A)\right|^2=1/2$, we have $\phi_\pm(0)=\frac12f\left(\sqrt{-A/2}\right)$. By the change of variables $w=u^2+A/2$ on the two branches, we obtain
\[
\int_{U_+\cup U_-}\frac{f(u)}{|P(u)|}\,\mathrm dA_u
=\int_{|w|<d}
\frac{\phi_+(w)+\phi_-(w)}{\left|w^2-D/4\right|}\,\mathrm dA_w.
\]
Decrease $\delta$ so that $\delta<d^2/4$. Applying Lemma~\ref{lem:quadratic-node} with $\lambda=D/4$ gives
\begin{equation}\label{eq:weighted-quartic-D-local}
\left|\int_{U_+\cup U_-}\frac{f(u)}{|P(u)|}\,\mathrm dA_u-\pi f\left(\sqrt{-A/2}\right)\log\frac4{|D|}\right|\le C\|f\|_{C^1}.
\end{equation}
On the complement of $U_+\cup U_-$, we have $|w|\ge d$, and hence
$|P(u)|=\left|w^2-D/4\right|\ge d^2-|D|/4\ge(15d^2)/16$.
Consequently,
\[
\left|\int_{\left\{|u|<2\right\}\setminus\left(U_+\cup U_-\right)}\frac{f(u)}{|P(u)|}\,\mathrm dA_u\right|\le C\|f\|_{C^0}.
\]
Together with \eqref{eq:weighted-quartic-D-local}, this gives
\[
\left|\int_{|u|<2}\frac{f(u)}{|P(u)|}\,\mathrm dA_u-\pi f\left(\sqrt{-A/2}\right)\log\frac4{|D|}\right|\le C\|f\|_{C^1}.
\]
Finally, since $4|B|\ge1-|D|>1-\delta$, we have
\[
\log\left(1+\frac{1}{|B|}\right)\le\log\left(1+\frac4{1-\delta}\right),\qquad\left|\log\left(1+\frac{1}{|D|}\right)-\log\frac4{|D|}\right|=\left|\log\frac{1+|D|}{4}\right|\le C.
\]
Together with the preceding integral estimate, these bounds prove \eqref{eq:even-weighted-quartic} in this region.

\medskip
\noindent\textbf{Region 3: $|B|\ge\delta$ and $|D|\ge\delta$.}

This region is a compact subset of $\mathcal S^{\mathrm{reg}}$ where all roots of $P$ are simple, so there exists $\sigma>0$, depending only on $\delta$, such that the four roots $u_1,\ldots,u_4$ satisfy $|u_j-u_k|\ge\sigma$ whenever $j\ne k$. Set $U_j\coloneqq\left\{|u-u_j|<\sigma/4\right\}$ for $j=1,\ldots,4$. These disks are pairwise disjoint, and the factorization $P(u)=\prod_{j=1}^4(u-u_j)$ gives
\[
|P(u)|\ge\left(\frac{3\sigma}{4}\right)^3|u-u_j|\quad(u\in U_j),\qquad|P(u)|\ge\left(\frac{\sigma}{4}\right)^4\quad\left(u\notin\bigcup_{j=1}^4U_j\right).
\]
Since all roots lie in $|u|<2$, Lemmas~\ref{lem:quartic-bounds} and~\ref{lem:elementary-bounds} give
\[
\begin{aligned}
\left|\int_{|u|<2}\frac{f(u)}{|P(u)|}\,\mathrm dA_u\right|&\le\|f\|_{C^0}\left(\sum_{j=1}^4\int_{U_j\cap\left\{|u|<2\right\}}\frac{\mathrm dA_u}{|P(u)|}+\int_{\left\{|u|<2\right\}\setminus\bigcup_jU_j}\frac{\mathrm dA_u}{|P(u)|}\right)\\
&\le C\|f\|_{C^0}\left(\sum_{j=1}^4\int_{|u|<2}\frac{\mathrm dA_u}{|u-u_j|}+4\pi\right)\le C\|f\|_{C^0}.
\end{aligned}
\]
Moreover, since $|B|,|D|\ge\delta$, we have both
\[
\log\left(1+|B|^{-1}\right)\le\log\left(1+\delta^{-1}\right),\qquad\log\left(1+|D|^{-1}\right)\le\log\left(1+\delta^{-1}\right).
\]
Thus both logarithmic terms in \eqref{eq:even-weighted-quartic} are bounded by $C\|f\|_{C^0}$. This proves the estimate in the third region and completes the proof.
\end{proof}

For Theorem~\ref{thm:uniform-logarithmic-comparison}, the weight is the squared modulus of the polynomial representing a tangent vector after rescaling. Taking $f=|T|^2$ in Lemma~\ref{lem:even-weighted-quartic} gives the following corollary.

\begin{corollary}\label{cor:polynomial-weighted-quartic}
There exists an absolute constant $C>0$ such that, for every $(A,B)\in\mathcal S^{\mathrm{reg}}$ and every polynomial $T(u)=T_0+T_2u^2+T_4u^4$, we have
\[
\int_{|u|<2}\frac{|T(u)|^2}{|P(u)|}\,\mathrm dA_u=\pi\log\left(1+\frac{1}{|B|}\right)|T_0|^2+\pi\log\left(1+\frac{1}{|D|}\right)\left|T_0-\frac A2T_2+\frac{A^2}{4}T_4\right|^2+E,
\]
where $|E|\le C\left(|T_0|^2+|T_2|^2+|T_4|^2\right)$.
\end{corollary}

\begin{proof}
Set $f(u)\coloneqq|T(u)|^2$. Then $f$ is even, and the Cauchy--Schwarz inequality and the product rule give
\[
\|f\|_{C^1}
\le C\sup_{|u|\le2}\left(|T(u)|^2+\left|T'(u)\right|^2\right)
\le C\left(|T_0|^2+|T_2|^2+|T_4|^2\right).
\]
Moreover, $f(0)=|T_0|^2$ and $f\left(\sqrt{-A/2}\right)=\left|T_0-AT_2/2+A^2T_4/4\right|^2$. Applying Lemma~\ref{lem:even-weighted-quartic} proves the assertion.
\end{proof}

\subsection{Smooth dependence on parameters}

The following lemma will be used to prove the tangential extension in Theorem~\ref{thm:normal-tangential-behavior}\revadd{\textup{(2)}}.

\begin{lemma}\label{lem:moving-singularity}
Fix $d>0$, and let $\Omega\subset\mathbb C^2$ be open such that $\kappa\ne0$ and $|\alpha/\kappa|\le d/2$ for every $(\kappa,\alpha)\in\Omega$. Suppose $G(w,\kappa,\alpha)$ is smooth on a neighborhood of $\left\{|w|\le d\right\}\times\Omega$. Then the function
\[
I(\kappa,\alpha)\coloneqq\int_{|w|<d}\frac{G(w,\kappa,\alpha)}{\left|w+\alpha/\kappa\right|}\,\mathrm dA_w,\quad\text{where } \mathrm dA_w\coloneqq\frac{\mathrm i}{2}\,\mathrm dw\wedge\mathrm d\bar w,
\]
is smooth on $\Omega$.
\end{lemma}

\begin{proof}
Choose $\chi\in C_c^\infty\left(\left\{|w|<d\right\}\right)$ such that $\chi=1$ on $|w|\le3d/4$. Decompose
\[
I(\kappa,\alpha)=\int_{|w|<d}\frac{\chi(w)G(w,\kappa,\alpha)}{\left|w+\alpha/\kappa\right|}\,\mathrm dA_w+\int_{|w|<d}
\frac{(1-\chi(w))G(w,\kappa,\alpha)}{\left|w+\alpha/\kappa\right|}\,\mathrm dA_w.
\]
On the support of $1-\chi$, we have $|w+\alpha/\kappa|\ge|w|-|\alpha/\kappa|\ge d/4$. Thus the second integral is smooth by differentiation under the integral sign.

For the first integral, extend $\chi G$ by zero outside $|w|<d$ and set $v=w+\alpha/\kappa$. Then
\[
\int_{|w|<d}
\frac{\chi(w)G(w,\kappa,\alpha)}{\left|w+\alpha/\kappa\right|}\,\mathrm dA_w
=
\int_{\mathbb C}
\frac{(\chi G)(v-\alpha/\kappa,\kappa,\alpha)}{|v|}\,\mathrm dA_v.
\]
The numerator and all its parameter derivatives are smooth and uniformly bounded on compact subsets of $\Omega$, with support contained in $|v|<3d/2$. Since $|v|^{-1}$ is locally integrable, differentiation under the integral sign is justified to every order by dominated convergence. Hence the first integral is smooth, completing the proof.
\end{proof}

The preceding results provide uniform estimates for the weighted quartic integrals and smooth parameter dependence for integrals with moving singularities. In the next section, we combine the quartic estimates with the area formula to prove Theorem~\ref{thm:uniform-logarithmic-comparison}.

\section{Uniform logarithmic comparison}\label{sec:logarithmic-comparison}

In this section, we prove Theorem~\ref{thm:uniform-logarithmic-comparison} using the area formula and the integral estimates established in the preceding sections.

Recall that $\xi=\mathrm dz/y\in H^0\left(C,K_C\right)$ and $\xi=h(s)\,\mathrm ds$ on $U_a=\left\{|s|<r\right\}$, where $s^2=z-a$ and $h$ is holomorphic and nonvanishing near $\overline{U_a}$. After shrinking $\mathcal U$ if necessary, we may fix constants $M>m>0$ such that
\begin{equation}\label{eq:uniform-local-bounds}
m\le|h(s)|\le M,\qquad\frac12<|\kappa|<\frac32,\qquad0<2\rho=2\max\left\{\left|\frac{\alpha}{\kappa}\right|^{1/2},\left|\frac{\beta}{\kappa}\right|^{1/4}\right\}<r<1,
\end{equation}
where the bound for $h$ holds for $|s|\le r$ and the last condition applies to $q\in\mathcal U\cap\mathcal B^{\mathrm{reg}}$.

For $v=\dot\kappa\,\partial_\kappa+\dot\alpha\,\partial_\alpha+\dot\beta\,\partial_\beta\in T_q\mathcal B$, let $\dot q$ be the corresponding quadratic differential, and set $T_{\dot q}(s)\coloneqq\dot\kappa s^4+\dot\alpha s^2+\dot\beta$. Then on $U_a$, we have
\[
q=\left(\kappa s^4+\alpha s^2+\beta\right)h(s)^2\,\mathrm ds^2,\qquad\dot q=T_{\dot q}(s)h(s)^2\,\mathrm ds^2.
\]
For $q\in\mathcal U\cap\mathcal B^{\mathrm{reg}}$, Lemma~\ref{lem:SK-area-formula} gives
\begin{equation}\label{eq:SK-local-area}
\frac4{\mathrm i}\,\omega_{\mathrm{SK}}\left(\dot q,\overline{\dot q}\right)
=\int_{|s|<r}
\frac{\left|T_{\dot q}(s)h(s)\right|^2}
{\left|\kappa s^4+\alpha s^2+\beta\right|}\,\mathrm dA_s
+\int_{C\setminus U_a}\frac{|\dot q|^2}{|q|}
\eqqcolon\mathrm{I}+\mathrm{II}.
\end{equation}
Since all zeros of $q$ lie in $U_a$, the exterior integral $\mathrm{II}$ is well-defined for every $q\in\mathcal U$.

We first control this exterior integral. Besides its use in the comparison below, its smoothness will be needed for the tangential extensions in Theorem~\ref{thm:normal-tangential-behavior}\textup{(2)}.

\begin{lemma}\label{lem:exterior-integral}
After shrinking $\mathcal U$ if necessary, the integral $\mathrm{II}$ defines a smooth family of positive-definite Hermitian quadratic forms on $T\mathcal B|_{\mathcal U}$. Moreover, there exist constants $c,C>0$ such that, for every $q\in\mathcal U$ and $\dot q\in T_q\mathcal B$,
\[
c\left(|\dot\kappa|^2+|\dot\alpha|^2+|\dot\beta|^2\right)\le\mathrm{II}\le C\left(|\dot\kappa|^2+|\dot\alpha|^2+|\dot\beta|^2\right).
\]
\end{lemma}

\begin{proof}
Set
\[
H_0(\dot q)\coloneqq\int_{C\setminus U_a}\frac{|\dot q|^2}{|q_0|}.
\]
Since $q_0$ has no zeros on $C\setminus U_a$, the integral is finite. If $H_0(\dot q)=0$, then $\dot q$ vanishes on the nonempty open set $C\setminus\overline{U_a}$ and hence vanishes identically. Thus $H_0$ is a positive-definite Hermitian quadratic form on $H^0\left(C,K_C^2\right)$. By finite-dimensional norm equivalence, there exist constants $a_0,b_0>0$ such that
\[
a_0\left(|\dot\kappa|^2+|\dot\alpha|^2+|\dot\beta|^2\right)\le H_0(\dot q)\le b_0\left(|\dot\kappa|^2+|\dot\alpha|^2+|\dot\beta|^2\right).
\]
On $C\setminus U_a$, we have $q/q_0=\kappa+\alpha/(z-a)+\beta/(z-a)^2$, which converges uniformly to $1$ as $q\to q_0$. After shrinking $\mathcal U$, we may assume $1/2\le|q/q_0|\le2$. Consequently,
\[
\frac12H_0(\dot q)\le\mathrm{II}\le2H_0(\dot q),
\]
which proves the two-sided estimate.

Finally, since $q/q_0$ is smooth and nonvanishing on the fixed compact set $C\setminus U_a$, the function $|q/q_0|^{-1}$ and all its parameter derivatives are locally uniformly bounded. Differentiation under the integral sign shows that $\mathrm{II}$ depends smoothly on $q$, completing the proof.
\end{proof}

It remains to estimate the integral over $U_a$. The rescaling $s=\rho u$ allows us to apply Corollary~\ref{cor:polynomial-weighted-quartic}, while the preceding lemma controls the exterior contribution.

\begin{comparisonrestated}
Shrinking $\mathcal U$ if necessary, there exist constants $c,C>0$ such that
\[
c\,\omega_{\log}\le\omega_{\mathrm{SK}}\le C\,\omega_{\log}
\qquad\text{on }\mathcal U\cap\mathcal B^{\mathrm{reg}}.
\]
\end{comparisonrestated}

\begin{proof}
Fix $q=q(\kappa,\alpha,\beta)\in\mathcal U\cap\mathcal B^{\mathrm{reg}}$ and a tangent vector $v=\dot\kappa\,\partial_\kappa+\dot\alpha\,\partial_\alpha+\dot\beta\,\partial_\beta\in T_q\mathcal B$. Let $\dot q$ be the quadratic differential corresponding to $v$. Recall that, on $U_a$, we have $\dot q=T_{\dot q}(s)\xi^2$, where $T_{\dot q}(s)=\dot\kappa s^4+\dot\alpha s^2+\dot\beta$. Set
\[
N\coloneqq|\dot\kappa|^2+|\dot\alpha|^2+\rho^{-2}|\dot\beta|^2,
\qquad
J\coloneqq\int_{|u|<2}
\frac{\left|T_{\dot q}(\rho u)\right|^2}{|P(u)|}\,\mathrm dA_u,
\]
where $P(u)=u^4+\widehat\alpha u^2+\widehat\beta$ is the normalized quartic polynomial introduced in the preceding section, with $(A,B)=\left(\widehat\alpha,\widehat\beta\right)$. Under the substitution $s=\rho u$, we have
\begin{equation}\label{eq:normalized-quartic}
\kappa s^4+\alpha s^2+\beta=\kappa\rho^4P(u).
\end{equation}
By \eqref{eq:SK-local-area} and the definition of $\omega_{\log}$, we have
\[
\frac4{\mathrm i}\,\omega_{\mathrm{SK}}\left(\dot q,\overline{\dot q}\right)=\mathrm{I}+\mathrm{II},\qquad\frac2{\mathrm i}\,\omega_{\log}\left(\dot q,\overline{\dot q}\right)=N+\rho^{-2}\Lambda_1|\dot\beta|^2+\rho^{-2}\Lambda_2|\mathrm dt(\dot q)|^2.
\]
Thus it suffices to establish
\begin{equation}\label{eq:target-comparison}
c\left(N+\rho^{-2}\Lambda_1|\dot\beta|^2+\rho^{-2}\Lambda_2|\mathrm dt(\dot q)|^2\right)\le\mathrm{I}+\mathrm{II}\le C\left(N+\rho^{-2}\Lambda_1|\dot\beta|^2+\rho^{-2}\Lambda_2|\mathrm dt(\dot q)|^2\right)
\end{equation}
for some constants $c,C>0$, independent of $q$ and $\dot q$.

\medskip
\noindent\textbf{Step 1.}\revadd{ }We first compare $\mathrm{I}+\mathrm{II}$ with $\rho^{-2}J$.

Split $\mathrm{I}=\mathrm{I}_1+\mathrm{I}_2$, where $\mathrm{I}_1$ and $\mathrm{I}_2$ are the contributions from $|s|<2\rho$ and $2\rho<|s|<r$, respectively. By \eqref{eq:normalized-quartic}, the substitution $s=\rho u$ gives
\[
\mathrm{I}_1\coloneqq\int_{|s|<2\rho}\frac{\left|T_{\dot q}(s)h(s)\right|^2}{\left|\kappa s^4+\alpha s^2+\beta\right|}\,\mathrm dA_s=\frac1{|\kappa|\rho^2}\int_{|u|<2}\frac{\left|T_{\dot q}(\rho u)\right|^2\left|h(\rho u)\right|^2}{|P(u)|}\,\mathrm dA_u.
\]
Using \eqref{eq:uniform-local-bounds}, we obtain
\[
\frac{2m^2}{3}\rho^{-2}J\le\mathrm{I}_1\le2M^2\rho^{-2}J.
\]
On the annulus $2\rho<|s|<r$, the Cauchy--Schwarz inequality and Lemma~\ref{lem:quartic-bounds} give
\[
|T_{\dot q}(s)|^2\le3\left(|\dot\beta|^2+|\dot\alpha|^2|s|^4+|\dot\kappa|^2|s|^8\right),\qquad|\kappa s^4+\alpha s^2+\beta|=\left|\kappa\rho^4P(s/\rho)\right|\ge\frac{11}{16}|\kappa||s|^4.
\]
Since $|\kappa|>1/2$, integration yields
\[
\begin{aligned}
\mathrm{I}_2&\coloneqq\int_{2\rho<|s|<r}\frac{\left|T_{\dot q}(s)h(s)\right|^2}{\left|\kappa s^4+\alpha s^2+\beta\right|}\,\mathrm dA_s\le\frac{96M^2}{11}\int_{2\rho<|s|<r}\left(\frac{|\dot\beta|^2}{|s|^4}+|\dot\alpha|^2+|\dot\kappa|^2|s|^4\right)\mathrm dA_s\\
&\qquad\le\frac{192\pi M^2}{11}\left(\frac{|\dot\beta|^2}{8\rho^2}+\frac{r^2}{2}|\dot\alpha|^2+\frac{r^6}{6}|\dot\kappa|^2\right)\le C_{\mathrm a}N,
\end{aligned}
\]
where $C_{\mathrm a}>0$ depends only on $M$ and $r$. By Lemma~\ref{lem:exterior-integral} and $\rho<1$, we also have $c_0\left(|\dot\kappa|^2+|\dot\alpha|^2\right)\le\mathrm{II}\le C_0N$ for some constants $c_0,C_0>0$. Combining these estimates, we obtain
\begin{equation}\label{eq:quartic-integral-comparison}
c_1\rho^{-2}J
\le\mathrm{I}+\mathrm{II}
\le C_1\left(\rho^{-2}J+N\right)
\end{equation}
for some constants $c_1,C_1>0$.

\medskip
% TRACK FORMAT: whitespace-only change; see changes_full.md.
\noindent\textbf{Step 2.} We next establish a lower bound for $\mathrm{I}+\mathrm{II}$ in terms of $N$. By Lemma~\ref{lem:exterior-integral}, we already have $|\dot\kappa|^2+|\dot\alpha|^2\le c_0^{-1}\mathrm{II}$. It remains to control $\rho^{-2}|\dot\beta|^2$.

Since $|P(u)|\le|u|^4+|u|^2+1\le21$ on $|u|<2$, we obtain
\[
J\ge\frac1{21}\int_{|u|<2}|T_{\dot q}(\rho u)|^2\,\mathrm dA_u=\frac1{21}\int_{|u|<2}\left|\dot\beta+\rho^2\dot\alpha u^2+\rho^4\dot\kappa u^4\right|^2\,\mathrm dA_u\ge\frac{4\pi}{21}|\dot\beta|^2,
\]
where the last inequality follows from the orthogonality of $1,u^2,u^4$ on the disk $|u|<2$. Consequently, \eqref{eq:quartic-integral-comparison} gives
\[
\rho^{-2}|\dot\beta|^2\le\frac{21}{4\pi}\rho^{-2}J\le\frac{21}{4\pi c_1}(\mathrm{I}+\mathrm{II}).
\]
Combining this with the estimate for $\mathrm{II}$, we obtain
\begin{equation}\label{eq:coefficient-lower-bound}
N\le C_2(\mathrm{I}+\mathrm{II}),\qquad C_2\coloneqq c_0^{-1}+\frac{21}{4\pi c_1}.
\end{equation}

\medskip
\noindent\textbf{Step 3.} We now identify the two logarithmic terms and complete the proof of \eqref{eq:target-comparison}.

For $(A,B)=\left(\widehat\alpha,\widehat\beta\right)$, we have $D=\widehat\alpha^2-4\widehat\beta=-4t/\left(\kappa\rho^4\right)$, and hence $\log\left(1+|B|^{-1}\right)=\Lambda_1$ and $\log\left(1+|D|^{-1}\right)=\Lambda_2$. Applying Corollary~\ref{cor:polynomial-weighted-quartic} to $T_{\dot q}(\rho u)=\dot\beta+\rho^2\dot\alpha u^2+\rho^4\dot\kappa u^4$, we obtain
\[
J=\pi\Lambda_1|\dot\beta|^2+\pi\Lambda_2\left|\dot\beta-\frac{\widehat\alpha\rho^2}{2}\dot\alpha+\frac{\widehat\alpha^2\rho^4}{4}\dot\kappa\right|^2+E,\quad\text{and}\quad|E|\le C_3\left(|\dot\beta|^2+\rho^4|\dot\alpha|^2+\rho^8|\dot\kappa|^2\right),
\]
where $C_3>0$ is an absolute constant. Since $t=\beta-\alpha^2/(4\kappa)$ and $\widehat\alpha\rho^2=\alpha/\kappa$, we have
\begin{equation}\label{eq:dt-differential}
\dot\beta-\frac{\widehat\alpha\rho^2}{2}\dot\alpha+\frac{\widehat\alpha^2\rho^4}{4}\dot\kappa=\dot\beta-\frac{\alpha}{2\kappa}\dot\alpha+\frac{\alpha^2}{4\kappa^2}\dot\kappa=\mathrm dt(\dot q).
\end{equation}
Multiplying the preceding expansion of $J$ by $\rho^{-2}$ and using the remainder estimate, we obtain
\begin{equation}\label{eq:polynomial-logarithmic-error}
\left|\rho^{-2}J-\pi\rho^{-2}\left(\Lambda_1|\dot\beta|^2+\Lambda_2|\mathrm dt(\dot q)|^2\right)\right|=\rho^{-2}|E|\le C_3\left(\rho^{-2}|\dot\beta|^2+\rho^2|\dot\alpha|^2+\rho^6|\dot\kappa|^2\right)\le C_3N,
\end{equation}
where the last inequality follows from $\rho<1$. By \eqref{eq:quartic-integral-comparison} and \eqref{eq:polynomial-logarithmic-error}, we have
\[
\mathrm{I}+\mathrm{II}\le C_1\left(\rho^{-2}J+N\right)\le C_1\left((1+C_3)N+\pi\rho^{-2}\Lambda_1|\dot\beta|^2+\pi\rho^{-2}\Lambda_2|\mathrm dt(\dot q)|^2\right).
\]
This proves the upper bound in \eqref{eq:target-comparison}.

Conversely, combining \eqref{eq:quartic-integral-comparison}, \eqref{eq:coefficient-lower-bound}, and \eqref{eq:polynomial-logarithmic-error}, we obtain
\[
N+\pi\rho^{-2}\left(\Lambda_1|\dot\beta|^2+\Lambda_2|\mathrm dt(\dot q)|^2\right)\le\rho^{-2}J+(1+C_3)N\le\left(c_1^{-1}+(1+C_3)C_2\right)(\mathrm I+\mathrm{II}).
\]
This proves the lower bound in \eqref{eq:target-comparison} after adjusting the constant.

This completes the proof of Theorem~\ref{thm:uniform-logarithmic-comparison}.
\end{proof}

At a fixed point of either nodal stratum, the following corollary reduces Theorem~\ref{thm:uniform-logarithmic-comparison} to a local comparison with one logarithmic term, consistent with the models in \cite[Theorem~1.1.1]{HuangWangXu}. The constants in this local comparison may depend on the fixed point.

\begin{corollary}\label{cor:nodal-local-comparison}
Let $S$ be either $\mathcal B_1$ or $\mathcal B_{\mathrm{ab}}$, and fix $q'\in S\cap\mathcal U$. Set $\lambda=\beta$ if $S=\mathcal B_1$, and $\lambda=t$ if $S=\mathcal B_{\mathrm{ab}}$. Then there exist a neighborhood $\mathcal V\subset\mathcal U$ of $q'$ and constants $c,C>0$ such that
\[
c\,\omega_{\mathrm{loc}}\le\omega_{\mathrm{SK}}\le C\,\omega_{\mathrm{loc}}\qquad\text{on }\mathcal V\cap\mathcal B^{\mathrm{reg}},
\]
where
\[
\omega_{\mathrm{loc}}\coloneqq\frac{\mathrm i}{2}\left(\mathrm d\kappa\wedge\mathrm d\bar\kappa+\mathrm d\alpha\wedge\mathrm d\bar\alpha+\log\left(1+|\lambda|^{-1}\right)\,\mathrm d\lambda\wedge\mathrm d\bar\lambda\right).
\]
\end{corollary}

\begin{proof}
Since $q'\in S$ and $q'\notin\mathcal B_4$, the defining equations of the two strata imply $\alpha(q')\ne0$. Moreover, at $q'$, we have $|\beta/\kappa|^{1/2}=0$ if $S=\mathcal B_1$, and $|\beta/\kappa|^{1/2}=\frac12|\alpha/\kappa|$ if $S=\mathcal B_{\mathrm{ab}}$. Thus, in either case, $|\beta/\kappa|^{1/2}<|\alpha/\kappa|$. By continuity, after shrinking $\mathcal V$ if necessary, this inequality holds throughout $\mathcal V$. Consequently, $\rho^2=|\alpha/\kappa|$ is bounded above and below by positive constants on $\mathcal V\cap\mathcal B^{\mathrm{reg}}$.

If $S=\mathcal B_1$, then $t$ stays away from zero, so $\Lambda_2$ is bounded and $1+\Lambda_1$ is bounded above and below by positive multiples of $\log\left(1+|\beta|^{-1}\right)$. If $S=\mathcal B_{\mathrm{ab}}$, then $\beta$ stays away from zero, so $\Lambda_1$ is bounded and $\Lambda_2$ is bounded above and below by positive multiples of $\log\left(1+|t|^{-1}\right)$. Fix $q\in\mathcal V\cap\mathcal B^{\mathrm{reg}}$ and $v=\dot\kappa\,\partial_\kappa+\dot\alpha\,\partial_\alpha+\dot\beta\,\partial_\beta\in T_q\mathcal B$. By \eqref{eq:dt-differential}, since $\alpha/\kappa$ is bounded on $\mathcal V$, we have
\[
|\mathrm dt(v)|^2\le C\left(|\dot\kappa|^2+|\dot\alpha|^2+|\dot\beta|^2\right),
\qquad
|\dot\beta|^2\le C\left(|\dot\kappa|^2+|\dot\alpha|^2+|\mathrm dt(v)|^2\right).
\]
Combining these estimates with the preceding bounds for $\rho^{-2}$ and the logarithmic coefficients, we obtain constants $c_0,C_0>0$ such that
\[
\begin{aligned}
&c_0\left(\frac2{\mathrm i}\omega_{\mathrm{loc}}(v,\overline v)\right)=c_0\left(|\dot\kappa|^2+|\dot\alpha|^2+\log(1+|\lambda|^{-1})|\mathrm d\lambda(v)|^2\right)\\
&\qquad\le\frac2{\mathrm i}\omega_{\log}(v,\overline v)\le C_0\left(|\dot\kappa|^2+|\dot\alpha|^2+\log(1+|\lambda|^{-1})|\mathrm d\lambda(v)|^2\right)=C_0\left(\frac2{\mathrm i}\omega_{\mathrm{loc}}(v,\overline v)\right).
\end{aligned}
\]
The assertion follows from Theorem~\ref{thm:uniform-logarithmic-comparison}.
\end{proof}

\section{Transverse asymptotics and tangential extension}\label{sec:normal-tangential-behavior}

We prove the two assertions of Theorem~\ref{thm:normal-tangential-behavior} separately.

\subsection{The transverse coefficient}\label{subsec:transverse-coefficient}

\begin{behaviorrestated1}
After shrinking $\mathcal U$ if necessary, we have, uniformly for $q\in\mathcal U\cap\mathcal B^{\mathrm{reg}}$,
\[
\omega_{\mathrm{SK}}\left(\partial_\beta,\overline{\partial_\beta}\right)
=\frac{\mathrm i\pi}{4|\kappa|\rho^2}
\left(
|h_0|^2\Lambda_1+
\left|H\left(-\frac{\alpha}{2\kappa}\right)\right|^2\Lambda_2
\right)
+O\left(\rho^{-2}\right).
\]
Moreover, $-\mathrm i\,\omega_{\mathrm{SK}}\left(\partial_\beta,\overline{\partial_\beta}\right)\to+\infty$ as $q$ approaches any point of $\mathcal B_4\cap\mathcal U$ through the regular locus.
\end{behaviorrestated1}

\begin{proof}
Fix $q=q(\kappa,\alpha,\beta)\in\mathcal U\cap\mathcal B^{\mathrm{reg}}$. The tangent vector $\partial_\beta$ corresponds to $\dot q=\xi^2$. By Lemma~\ref{lem:SK-area-formula}, we have
\begin{equation}\label{eq:normal-area-decomposition}
\frac4{\mathrm i}\,\omega_{\mathrm{SK}}\left(\partial_\beta,\overline{\partial_\beta}\right)=\int_{|s|<r}\frac{|h(s)|^2}{\left|\kappa s^4+\alpha s^2+\beta\right|}\,\mathrm dA_s+\int_{C\setminus U_a}\frac{\left|\xi^2\right|^2}{|q|}\eqqcolon\mathrm{I}+\mathrm{II}.
\end{equation}
By Lemma~\ref{lem:exterior-integral}, we have $0\le\mathrm{II}\le C$ uniformly in $q$. Set $R\coloneqq r/\rho>2$ and $P(u)=u^4+\widehat\alpha u^2+\widehat\beta$. The substitution $s=\rho u$ and \eqref{eq:normalized-quartic} give
\[
\mathrm{I}=\frac1{|\kappa|\rho^2}\int_{|u|<R}\frac{|h(\rho u)|^2}{|P(u)|}\,\mathrm dA_u.
\]
On $|u|\le2$, set $f_\rho(u)\coloneqq|h(\rho u)|^2$. Since $h$ is even, so is $f_\rho$. Moreover, since $2\rho<r$ and $h,h'$ are bounded on $|s|\le r$, we have $\|f_\rho\|_{C^1}\le C$, independently of $q$. In particular, $f_\rho(0)=|h_0|^2$ and $f_\rho\left(\sqrt{-\widehat\alpha/2}\right)=\left|H\left(-\alpha/(2\kappa)\right)\right|^2$.

Applying Lemma~\ref{lem:even-weighted-quartic} with $(A,B)=\left(\widehat\alpha,\widehat\beta\right)$, we obtain
\begin{equation}\label{eq:normal-weighted-logarithms}
\int_{|u|<2}\frac{|h(\rho u)|^2}{|P(u)|}\,\mathrm dA_u=\pi|h_0|^2\Lambda_1+\pi\left|H\left(-\frac{\alpha}{2\kappa}\right)\right|^2\Lambda_2+E_1(q),
\end{equation}
where $|E_1(q)|\le C$ uniformly for $q\in\mathcal U\cap\mathcal B^{\mathrm{reg}}$.

It remains to estimate the integral on $2<|u|<R$. By \eqref{eq:uniform-local-bounds} and Lemma~\ref{lem:quartic-bounds},
\[
0\le\int_{2<|u|<R}\frac{|h(\rho u)|^2}{|P(u)|}\,\mathrm dA_u\le\frac{16M^2}{11}\int_{|u|>2}|u|^{-4}\,\mathrm dA_u=\frac{4\pi M^2}{11}.
\]
Combining this with \eqref{eq:normal-area-decomposition} and \eqref{eq:normal-weighted-logarithms}, we obtain
\[
\left|\frac4{\mathrm i}\,\omega_{\mathrm{SK}}\left(\partial_\beta,\overline{\partial_\beta}\right)-\frac\pi{|\kappa|\rho^2}\left(|h_0|^2\Lambda_1+\left|H\left(-\frac{\alpha}{2\kappa}\right)\right|^2\Lambda_2\right)\right|\le\frac{|E_1(q)|+4\pi M^2/11}{|\kappa|\rho^2}+\mathrm{II}\le C\rho^{-2}.
\]
Here the last inequality uses $|\kappa|>1/2$, $\rho<1$, and the uniform bounds for $E_1(q)$ and $\mathrm{II}$. Since $C$ is independent of $q$, this proves the asserted estimate.

Finally, Theorem~\ref{thm:uniform-logarithmic-comparison} and $\mathrm d\beta(\partial_\beta)=\mathrm dt(\partial_\beta)=1$ give
\[
-\mathrm i\,\omega_{\mathrm{SK}}\left(\partial_\beta,\overline{\partial_\beta}\right)
\ge\frac{c}{2\rho^2}\left(1+\Lambda_1+\Lambda_2\right)
\ge\frac{c}{2\rho^2}.
\]
As $q$ approaches any point of $\mathcal B_4\cap\mathcal U$ through the regular locus, we have $\rho\to0$. This proves the divergence assertion.
\end{proof}

The transverse coefficient $\omega_{\mathrm{SK}}\left(\partial_\beta,\overline{\partial_\beta}\right)$ becomes singular as $q$ approaches either $\mathcal U\cap\mathcal B_1$ or $\mathcal U\cap\mathcal B_{\mathrm{ab}}$ through the regular locus. The following corollary describes the respective contributions of these two strata to this singular behavior.

\begin{corollary}\label{cor:transverse-branch-asymptotics}
Fix $0<\delta<1/8$. Uniformly for $q\in\mathcal U\cap\mathcal B^{\mathrm{reg}}$ with $|\widehat\beta|<\delta$, we have
\begin{equation}\label{eq:one-node-normal-asymptotics}
\omega_{\mathrm{SK}}\left(\partial_\beta,\overline{\partial_\beta}\right)
=\frac{\mathrm i\pi|h_0|^2}{4|\alpha|}
\log\frac{|\alpha|^2}{|\kappa|\,|\beta|}
+O(|\alpha|^{-1}).
\end{equation}
Similarly, uniformly for $q\in\mathcal U\cap\mathcal B^{\mathrm{reg}}$ with $|\widehat\Delta|<\delta$, we have
\begin{equation}\label{eq:square-normal-asymptotics}
\omega_{\mathrm{SK}}\left(\partial_\beta,\overline{\partial_\beta}\right)
=\frac{\mathrm i\pi}{4|\alpha|}
\left|H\left(-\frac{\alpha}{2\kappa}\right)\right|^2
\log\frac{|\alpha|^2}{|\kappa|\,|t|}
+O(|\alpha|^{-1}).
\end{equation}
\end{corollary}

\begin{proof}
In either region, $|\widehat\alpha|=1$, and hence $|\kappa|\rho^2=|\alpha|$. If $|\widehat\beta|<\delta$, then $|\widehat\Delta|\ge1-4\delta>1/2$, so $\Lambda_2$ is bounded and
\[
\Lambda_1=\log\frac1{|\widehat\beta|}+O(1)=\log\frac{|\alpha|^2}{|\kappa|\,|\beta|}+O(1).
\]
If $|\widehat\Delta|<\delta$, then $4|\widehat\beta|\ge1-\delta$, so $\Lambda_1$ is bounded and
\[
\Lambda_2=\log\frac4{|\widehat\Delta|}+O(1)=\log\frac{|\alpha|^2}{|\kappa|\,|t|}+O(1).
\]
Applying Theorem~\ref{thm:normal-tangential-behavior}\textup{(1)} and the preceding estimates, with $O(\rho^{-2})=O\left(|\alpha|^{-1}\right)$ since $|\kappa|$ is uniformly bounded, gives \eqref{eq:one-node-normal-asymptotics} and \eqref{eq:square-normal-asymptotics}.
\end{proof}

\subsection{The tangential extensions}\label{subsec:tangential-extension}

\begin{behaviorrestated2}
After shrinking $\mathcal U$ if necessary, the intrinsic metrics on $\mathcal B_1$ and $\mathcal B_{\mathrm{ab}}$ extend smoothly as positive-definite real $(1,1)$-forms to their respective closures in $\mathcal U$.

At every $q\in\mathcal B_4\cap\mathcal U$, the two extensions agree on the common tangent space $T_q\overline{\mathcal B}_1=T_q\overline{\mathcal B}_{\mathrm{ab}}=\operatorname{span}_{\mathbb C}\left\{\partial_\kappa,\partial_\alpha\right\}$. For $v=\dot\kappa\,\partial_\kappa+\dot\alpha\,\partial_\alpha$, their common value on $(v,\overline v)$ is
\[
\frac{\mathrm i}{4|\kappa|}
\int_C\left|\left(\dot\kappa(z-a)+\dot\alpha\right)\xi\right|^2.
\]
\end{behaviorrestated2}

\begin{proof}
We use $(\kappa,\alpha)$ as coordinates on the closures of the two strata, with $\beta=0$ on $\overline{\mathcal B}_1$ and $\beta=\alpha^2/(4\kappa)$ on $\overline{\mathcal B}_{\mathrm{ab}}$. We consider the two cases separately.

\medskip
\noindent\textbf{Case 1.}
Let $q=(z-a)(\kappa(z-a)+\alpha)\xi^2\in\mathcal B_1\cap\mathcal U$ and take $v=\dot\kappa\,\partial_\kappa+\dot\alpha\,\partial_\alpha\in T_q\mathcal B_1$, corresponding to $\dot q=(z-a)(\dot\kappa(z-a)+\dot\alpha)\xi^2$. By Lemma~\ref{lem:SK-area-formula},
\begin{equation}\label{eq:one-node-tangential-form}
\omega_{\mathrm{SK},\mathcal B_1}\left(v,\overline v\right)=\frac{\mathrm i}{4}\int_C\frac{|\dot q|^2}{|q|}=\frac{\mathrm i}{4}\int_C\frac{|z-a|}{\left|\kappa(z-a)+\alpha\right|}\left|\left(\dot\kappa(z-a)+\dot\alpha\right)\xi\right|^2.
\end{equation}
To prove smooth extension, we separate the local and exterior contributions. The substitution $w=s^2$ puts the local integral in the form treated by Lemma~\ref{lem:moving-singularity}.

Recall that $h(s)=H(s^2)$, where $H$ is holomorphic near $|w|\le r^2$. Under the two-to-one holomorphic map $w=s^2$, the integral in \eqref{eq:one-node-tangential-form} over $U_a$ becomes
\begin{equation}\label{eq:one-node-smooth-integral}
\mathrm{I}\left(v,\overline v\right)\coloneqq\int_{|s|<r}\frac{|s|^2\left|\dot\kappa s^2+\dot\alpha\right|^2|h(s)|^2}{\left|\kappa s^2+\alpha\right|}\,\mathrm dA_s=\frac1{2|\kappa|}\int_{|w|<r^2}\frac{\left|\dot\kappa w+\dot\alpha\right|^2|H(w)|^2}{\left|w+\alpha/\kappa\right|}\,\mathrm dA_w.
\end{equation}
After shrinking $\mathcal U$ if necessary, we may assume $|\alpha/\kappa|<r^2/2$. For fixed $(\dot\kappa,\dot\alpha)$, Lemma~\ref{lem:moving-singularity}, applied with $d=r^2$ and $G(w,\kappa,\alpha)=\left|\dot\kappa w+\dot\alpha\right|^2|H(w)|^2$, shows that the integral on the right-hand side is smooth in $(\kappa,\alpha)$, including at $\alpha=0$. Since $|\kappa|^{-1}$ is smooth, $\mathrm{I}\left(v,\overline v\right)$ also depends smoothly on $(\kappa,\alpha)$. As $\mathrm{I}$ is a Hermitian quadratic form in $(\dot\kappa,\dot\alpha)$, polarization shows that its coefficients are smooth. Hence the corresponding real $(1,1)$-form extends smoothly to $\overline{\mathcal B}_1\cap\mathcal U$. Similarly, define
\[
\mathrm{II}\left(v,\overline v\right)\coloneqq\int_{C\setminus U_a}\frac{|z-a|}{\left|\kappa(z-a)+\alpha\right|}\left|\left(\dot\kappa(z-a)+\dot\alpha\right)\xi\right|^2.
\]
Since $q$ is nonvanishing on $C\setminus U_a$ for all $q\in\mathcal U$, Lemma~\ref{lem:exterior-integral} implies that $\mathrm{II}$ also extends smoothly to $\overline{\mathcal B}_1\cap\mathcal U$. Consequently,
\[
\omega_{\mathrm{SK},\mathcal B_1}\left(v,\overline v\right)
=\frac{\mathrm i}{4}
\left(\mathrm{I}\left(v,\overline v\right)+\mathrm{II}\left(v,\overline v\right)\right)
\]
defines a smooth extension of $\omega_{\mathrm{SK},\mathcal B_1}$ to $\overline{\mathcal B}_1\cap\mathcal U$. At $\alpha=0$, the weight $|z-a|/\left|\kappa(z-a)+\alpha\right|$ equals $1/|\kappa|$ away from $a$. Therefore, at $q=q(\kappa,0,0)\in\mathcal B_4\cap\mathcal U$,
\begin{equation}\label{eq:one-node-boundary-value}
\omega_{\mathrm{SK},\mathcal B_1}\left(v,\overline v\right)=\frac{\mathrm i}{4|\kappa|}\int_C\left|\left(\dot\kappa(z-a)+\dot\alpha\right)\xi\right|^2.
\end{equation}
Since $\xi$ and $(z-a)\xi$ are linearly independent, the integral in \eqref{eq:one-node-boundary-value} is strictly positive unless $(\dot\kappa,\dot\alpha)=(0,0)$. Thus the extended form is positive definite along $\mathcal B_4$. Together with positivity on $\mathcal B_1$, this proves that the extension is positive definite.

\medskip
\noindent\textbf{Case 2.} Let $q=\kappa\left(z-a+\alpha/(2\kappa)\right)^2\xi^2\in\mathcal B_{\mathrm{ab}}\cap\mathcal U$. Since $\beta=\alpha^2/(4\kappa)$ on $\mathcal B_{\mathrm{ab}}$, any tangent vector $v\in T_q\mathcal B_{\mathrm{ab}}$ and its corresponding quadratic differential $\dot q$ can be written as
\[
v=\dot\kappa\,\partial_\kappa+\dot\alpha\,\partial_\alpha+\left(\frac{\alpha}{2\kappa}\dot\alpha-\frac{\alpha^2}{4\kappa^2}\dot\kappa\right)\partial_\beta,\qquad\dot q=\left(z-a+\frac{\alpha}{2\kappa}\right)\left(\dot\kappa(z-a)+\dot\alpha-\frac{\alpha}{2\kappa}\dot\kappa\right)\xi^2.
\]
By Lemma~\ref{lem:SK-area-formula},
\begin{equation}\label{eq:square-tangential-form}
\omega_{\mathrm{SK},\mathcal B_{\mathrm{ab}}}(v,\overline v)=\frac{\mathrm i}{4}\int_C\frac{|\dot q|^2}{|q|}=\frac{\mathrm i}{4|\kappa|}\int_C\left|\left(\dot\kappa(z-a)+\dot\alpha-\frac{\alpha}{2\kappa}\dot\kappa\right)\xi\right|^2.
\end{equation}
Here the common factor has cancelled, and the right-hand side is smooth in $(\kappa,\alpha)$ because $\xi$ and $(z-a)\xi$ are fixed holomorphic one-forms and $\kappa\ne0$. Thus \eqref{eq:square-tangential-form} defines a smooth extension to $\overline{\mathcal B}_{\mathrm{ab}}\cap\mathcal U$. Its positive definiteness follows from the linear independence of $\xi$ and $(z-a)\xi$. At $q=q(\kappa,0,0)\in\mathcal B_4$, the extended form satisfies
\begin{equation}\label{eq:square-boundary-value}
\omega_{\mathrm{SK},\mathcal B_{\mathrm{ab}}}\left(v,\overline v\right)
=\frac{\mathrm i}{4|\kappa|}
\int_C\left|\left(\dot\kappa(z-a)+\dot\alpha\right)\xi\right|^2.
\end{equation}
Comparing \eqref{eq:one-node-boundary-value} and \eqref{eq:square-boundary-value}, we see that the two extensions agree as real $(1,1)$-forms on their common tangent spaces along $\mathcal B_4$. Finally, both extensions are closed, since their exterior derivatives vanish on the respective dense open strata and extend smoothly to the closures. This completes the proof.
\end{proof}

\section*{\revadd{Funding}}

\revadd{B.X. is supported in part by the Project of Stable Support for Youth Team in Basic Research Field, CAS (Grant No.~YSBR-001), and NSFC (Grant No.~12271495).}

\section*{AI assistance}

AI tools were used for English-language editing, figure refinement, literature suggestions, and assistance with mathematical checks. The authors retain full responsibility for the originality of the work, the detailed verification of the arguments and references, and the final content.

\end{document}